\documentclass[11pt,reqno]{amsart}

\usepackage[T1]{fontenc}
\usepackage{amsmath,amssymb,amsthm,mathtools}
\usepackage{mathrsfs}
\usepackage{enumitem}
\usepackage[colorlinks=true,citecolor=blue,linkcolor=blue,urlcolor=blue]{hyperref}
\usepackage[margin=1.15in]{geometry}

\numberwithin{equation}{section}
\newtheorem{theorem}{Theorem}[section]
\newtheorem{proposition}[theorem]{Proposition}
\newtheorem{lemma}[theorem]{Lemma}
\newtheorem{corollary}[theorem]{Corollary}
\theoremstyle{definition}
\newtheorem{definition}[theorem]{Definition}
\newtheorem{example}[theorem]{Example}
\theoremstyle{remark}
\newtheorem{remark}[theorem]{Remark}

\newcommand{\D}{\mathbb D}
\newcommand{\T}{\mathbb T}

\newcommand{\C}{\mathbb C}
\newcommand{\A}{A^2(\D)}
\newcommand{\Alg}{\mathcal A_B}
\newcommand{\SB}{\mathcal S_B}

\newcommand{\Span}{\operatorname{span}}

\newcommand{\Ran}{\operatorname{Ran}}
\newcommand{\id}{\operatorname{id}}

\begin{document}

\title[Local-inverse hypergroups on Bergman space]
{Local-Inverse Hypergroups and Reducing Subspaces of Multiplication Operators on the Bergman Space}

\author{Anjian Xu}
\address{College of Mathematical Science, Chongqing University of Technology}
\email{xuaj@cqut.edu.cn}
\thanks{Supported partly by Scientific and Technological Research Program of Chongqing Municipal Education Commission(Grant No.KJZD-K202301109), Chongqing Science and Technology Commission (Grant No.CSTB2025NSCQ-LZX0075) and  Science and Technology Innovation Key R\&D Program of Chongqing.}

\begin{abstract}
Let $B$ be a finite Blaschke product of degree $n$, and let $M_B$ be
multiplication by $B$ on the Bergman space $A^2(\mathbb D)$.  The
analytic-continuation theory of the local inverses of $B$ gives a finite
family of bounded operators which spans the joint commutant
$\{M_B,M_B^*\}'$.  We show that the local-inverse classes determine a
finite commutative hypergroup: its convolution constants are obtained
by counting compositions of local inverse branches, and its Haar
weights are the cardinalities of the classes.  The normalized
local-inverse operators define a faithful unital $*$-representation of
the hypergroup convolution algebra onto $\{M_B,M_B^*\}'$.  Consequently,
the characters of this hypergroup index the minimal reducing
subspaces of $M_B$, and every reducing subspace is an orthogonal sum
of these character subspaces.  We give explicit computations for
$B(z)=z^n$ and for a cubic Blaschke product whose monodromy group is
$S_3$.  We further identify this hypergroup with the normalized orbital algebra of the monodromy group and characterize realizability by genus-zero branch-cycle data.  The boundary cyclic group gives a complementary Schur-ring model.
\end{abstract}

\date{Revised December 8, 2026}
\maketitle

\section{Introduction}

Let $\D$ be the open unit disc in the complex plane $\C$, let $dA$ denote normalized area measure, and let
\[A^2(\D)=\{f\in L^2(\D,dA):f\text{ is holomorphic on }\D\}\]
be the Bergman space.  For a bounded analytic function $\varphi\in H^{\infty}(\D)$, let $M_\varphi$ be the multiplication operator
\[(M_\varphi f)(z)=\varphi(z)f(z),\qquad f\in A^2(\D).\]
In particular, if $B$ is nn $n$-th order Blaschke product $B$ is the analytic function on $\mathbb{D}$ given by
$$B(z)=e^{i\theta}\prod_{i=1}^{n}\frac{z-a_i}{1-\bar{a}_iz},$$
where $\theta$ is a real number and $a_i\in\mathbb{D}$ for $1\leq
i\leq n$, then $M_B$ is a bounded subnormal operator.

Characterization of reducing subspaces of Toeplitz operator $T_{B}$ on the Bergman space have been of great interest for last two decades.
By a result of Thomson \cite{t1976,t1977}, it suffices to study reducing subspace of $M_{B}$ for a finite Blaschke product.
Although Thomson \cite{t1976,t1977} proved the results in the case of Hardy space, they can be generalized to Bergman space. 

The reducing-subspace problem for $M_B$ has a well-developed
analytic-continuation theory. Zhu first studied the reducing subspaces of $M_B$, and showed that $M_B$ has exactly two distinct minimal reducing
subspaces when the Blachke product is of order $2$ (cf.
\cite{Zhu}). Motivated by this fact, Zhu conjectured that the
number of minimal reducing subspaces of $T_B$ equals to the order
of $B$(cf. \cite{Zhu}). Guo, Sun, Zheng and Zhong showed that
in general this is not true (cf. \cite{gszz2009}), and they found
that the number of minimal reducing subspaces of $T_B$ equals to
the number of connected components of the Riemann surface of
$B(z)=B(w)$ when the order of $B$ is 3,4,6. Then they conjectured
that the number of minimal reducing subspaces of $T_B$ equals to
the number of connected components of the Riemann surface of
$B(z)=B(w)$ for any finite Blaschke product (the refined Zhu's
conjecture, cf. \cite{gszz2009}). Douglas, Sun and Zheng
\cite{DSZ} and \cite{DPW} proved the conjecture
positively. Tikaradze \cite{t2015} generalized results in
\cite{DSZ} to bounded smooth pseudoconvex domains in
$\mathbb{C}^{N}$. 

During the author's visit to TAMU in 2013, Ronald Douglas posed the question of how the results in \cite{DPW,DSZ} might be understood from an algebraic or geometric viewpoint. After that, Douglas, Keshari and the author\cite{DKX} constructed Bergman shift model for $M_B$ in 2016. The author \cite{Xu} proved that there is a one-to-one correspondence between characters of the cyclic group induced by Blaschke product and minimal reducing subspace for the case of Bergman space on the annulus $\A_{r}=\{z\in\D\big|\hspace{6pt} |z|>r\}$.

The central geometric object is the
fiber product
\[\SB=\{(z,w)\in\D^2:B(z)=B(w)\}.\]
Let $\Sigma$ be the critical-value set $\{B(z) \big|\hspace{6pt} B'(z)=0,z\in\D \}$, $X=\D\setminus B^{-1}(\Sigma)$,
and put
\[\SB^\circ=\{(z,w)\in X^2:B(z)=B(w)\}.\]
Its connected components correspond to equivalence classes of local
inverse branches under continuation in $X$. Equivalently, one may use
the connected components of the normalization of $\SB$. The raw
analytic set $\SB$ is not suitable for counting components: for
$B(z)=z^n$, all $n$ graphs meet at $(0,0)$, although there are $n$
local-inverse classes.  The bounded local-inverse
operators and the commutativity of the joint commutant $\{M_B,M_B^*\}'$ were first established by Douglas--Sun--Zheng and Douglas--Putinar--Wang,
respectively.  For completeness, both assertions are reproved by using normalized fiber values, an explicit
minimal-normal-extension argument, and the cyclic boundary monodromy in the appendix~\ref{app:analytic-proofs}.  These
facts imply that the number of minimal reducing subspaces is the number
of connected components of $\SB^\circ$.

The purpose of this paper is to make the multiplication structure
implicit in this description explicit and to identify its finite
permutation-theoretic content.  Near the unit circle, the local
inverses form a cyclic group of order $n$ \cite{cc2000}, and analytic continuation partitions this group into classes. Their class sums form a unital involution-closed algebra with nonnegative integral structure
constants; normalization gives a finite commutative hypergroup.  We
then identify the same algebra with the orbital adjacency algebra of
the monodromy action.  This yields an exact realizability criterion
in terms of branch-cycle tuples whose product is an $n$-cycle and
whose total ramification index is $n-1$.  The local-inverse operators
give a faithful unital $*$-representation of the hypergroup algebra
onto $\{M_B,M_B^*\}'$.

The analytic results themselves are established results
\cite{DSZ,DPW}. The normalized fiber model is closely related to the
Bergman bundle construction of Douglas--Keshari--Xu \cite{DKX}.
Hypergroups associated with analytic functions have an earlier history,
including Stephenson's work \cite{Stephenson}. The present treatment
organizes these connections through orbital intersection numbers and
branch-cycle realizability; no priority claim for the general
analytic-function/hypergroup correspondence is made.

This formulation has two benefits.  First, it provides a concrete
finite algebraic object attached to the analytic continuation
partition, rather than only the dimension of the commutant.  Second,
it makes the reducing projections accessible through the character
theory of a finite-dimensional commutative $C^*$-algebra.  The
construction is closely related to the theory of Schur rings over
finite groups; in the present setting the ambient group is cyclic.

We emphasize the scope of the result.  We construct a hypergroup
canonically from each finite Blaschke product.  The analytic
commutant description and its commutativity are proved in
Appendix~\ref{app:analytic-proofs} for completeness.  The algebraic step is the passage from the analytic-continuation partition to the normalized hypergroup convolution and its operator representation. Finally, we show that there is an one-to-one correspondence between the characters of the hypergroup and the minimal reducing subspaces of $M_B$.

\section{Local inverses and the commutant}

Throughout, $B$ is a finite Blaschke product of degree $n$:
\[B(z)=\eta\prod_{\nu=1}^n
       \frac{z-a_\nu}{1-\overline{a_\nu}z},
 \qquad |\eta|=1,\quad a_\nu\in\D,\]
where zeros are repeated according to multiplicity.  We write
\[\Alg=\{M_B,M_B^*\}'
 =\{X\in\mathcal B(A^2(\D)):XM_B=M_BX,\ XM_B^*=M_B^*X\}.\]
A local inverse of $B$ in the sense used here is a holomorphic map
$\rho$ on an open set $U\subset\D$ such that
\[B(\rho(z))=B(z),\qquad z\in U.\]
This is a symmetry branch of the relation $B(z)=B(w)$; it is not an
inverse branch satisfying $B(\rho(z))=z$.

Let
\[\Sigma=\{B(c):c\in\D,\ B'(c)=0\}\]
be the set of critical values.  At a point $z$ with
$B'(z)\ne0$ and $B(z)\notin\Sigma$, the equation
$B(w)=B(z)$ has $n$ distinct solutions, one of which is $w=z$.
The corresponding $n$ local branches will be denoted by
$\rho_0,\ldots,\rho_{n-1}$ after a choice of base point and
labeling.

To make the analytic foundation of the hypergroup construction, we need the following two theorems which are proved firstly by Douglas--Sun--Zheng and Douglas--Putinar--Wang respectively, and complete direct proofs are given in Appendix~\ref{app:analytic-proofs} for completeness of the content.

\begin{theorem}[Local-inverse commutant theorem]
\label{thm:DSZ}
There are finitely many analytic-continuation classes
$\mathcal G_0,\ldots,\mathcal G_{q-1}$ of local inverse branches of
$B$, corresponding to the connected components of $\SB^\circ$.  For each
class define, initially on a collar of the unit circle,
\begin{equation}\label{eq:Ej}
 (E_jf)(z)=\sum_{\rho\in\mathcal G_j}\rho'(z)f(\rho(z)).
\end{equation}
Each $E_j$ extends to a bounded operator on $A^2(\D)$, the operators
$E_0,\ldots,E_{q-1}$ are linearly independent, and
\begin{equation}\label{eq:commutant-span}
 \Alg=\Span\{E_0,\ldots,E_{q-1}\}.
\end{equation}
The class $\mathcal G_0$ consists of the identity branch, so $E_0=I$.
Moreover, if $\mathcal G_{j^*}$ is the class of the inverse branches
of those in $\mathcal G_j$, then
\begin{equation}\label{eq:adjoint}
 E_j^*=E_{j^*}.
\end{equation}
\end{theorem}

\begin{theorem}[Commutativity of the commutant]
\label{thm:DPW}
For every finite Blaschke product $B$, the von Neumann algebra
$\Alg=\{M_B,M_B^*\}'$ is commutative.
\end{theorem}

\begin{remark}
	These two theorems shown that $M_B$ has exactly $q$ minimal reducing subspaces, where $q$ is th number of connected components of the Riemann surface induced by $B(z)=B(w)$. 
\end{remark}

\section{The cyclic group at the boundary}

We next identify the local inverse branches on a sufficiently thin
annular neighborhood of $\T$ with a cyclic group.

\begin{lemma}[Boundary root coordinate]
\label{lem:root}
There is an inner annular collar $\Omega\subset\D$ of $\T$ and a
holomorphic injective function $u$ on a neighborhood of its closure such that
\[
 B(z)=u(z)^n,\qquad z\in\Omega.
\]
If $\omega=e^{2\pi i/n}$, the local inverse branches on $\Omega$ are
\[
 \rho_k(z)=u^{-1}(\omega^k u(z)),\qquad 0\le k<n,
\]
and satisfy
\[
 \rho_j\circ\rho_k=\rho_{j+k\;(\mathrm{mod}\ n)},\qquad
 \rho_0=\id.
\]
\end{lemma}

\begin{proof}
Since all zeros of $B$ lie in a compact subset of $\D$, there is a
collar $\Omega_0$ of $\T$ on which $B$ is holomorphic and nonzero.
The winding number of $B$ around $0$ on a positively oriented circle
in this collar is $n$.  Consequently the nonvanishing function
$B(z)/z^n$ has winding number zero on the annulus and admits a
holomorphic logarithm there.  Choose such a logarithm $L$ and set
\[
 u(z)=z\exp\!\left(\frac{L(z)}{n}\right).
\]
Then $u^n=B$ on $\Omega_0$.

For $\zeta\in\T$, $|u(\zeta)|=1$.  Also, logarithmic
differentiation of a finite Blaschke product gives
\[
 \frac{\zeta B'(\zeta)}{B(\zeta)}
 =\sum_{\nu=1}^n
   \frac{1-|a_\nu|^2}{|\zeta-a_\nu|^2}>0.
\]
Thus $B'$ and hence $u'$ do not vanish on $\T$.  The restriction
$u|_{\T}:\T\to\T$ has degree one, since $u^n=B$ and $B|_{\T}$ has
degree $n$.  It is therefore a one-to-one covering of the circle.
After shrinking the collar, the inverse function theorem and
compactness imply that $u$ is injective on a two-sided annular
neighborhood $\Omega_1$ of $\T$.  Its image contains an annulus
$\{r<|w|<1\}$ for some $r<1$.  Restrict to the inner collar
\[
 \Omega=u^{-1}(\{r<|w|<1\})\cap\Omega_1.
\]
Then $u$ maps $\Omega$ biholomorphically onto the rotation-invariant
annulus $\{r<|w|<1\}$.  Consequently each map
$\rho_k(z)=u^{-1}(\omega^ku(z))$ is well-defined on $\Omega$ and
maps $\Omega$ onto itself.  The composition identities follow from
the definition and injectivity of $u$.
\end{proof}

Fix this collar and write
\[
 G_n=\{\rho_0,\ldots,\rho_{n-1}\}.
\]
Under composition, $G_n$ is a cyclic group isomorphic to
$\mathbb Z_n$.  Analytic continuation identifies each local-inverse
class with a subset of this group.  Thus there is a partition
\begin{equation}\label{eq:partition}
 G_n=\mathcal G_0\sqcup\mathcal G_1\sqcup\cdots
       \sqcup\mathcal G_{q-1},
 \qquad \mathcal G_0=\{\rho_0\}.
\end{equation}
Set
\[
 d_j=|\mathcal G_j|,\qquad
 A_j=\sum_{\rho\in\mathcal G_j}\rho\in\mathbb C[G_n].
\]
Here $\mathbb C[G_n]$ denotes the ordinary group algebra of the
cyclic group $G_n$.

\begin{remark}
The partition in \eqref{eq:partition} is not an arbitrary partition
of $\mathbb Z_n$.  It is the partition induced by analytic
continuation of the branches of $B(z)=B(w)$.  In particular, its
classes are exactly the local-inverse classes appearing in
Theorem~\ref{thm:DSZ}.
\end{remark}

\section{The class-sum algebra and the hypergroup}

The key point is that the span of the class sums is closed under
multiplication.  We record the counting argument because it is what
produces the nonnegative integral structure constants.

\begin{lemma}[Closure of the class-sum space]
\label{lem:closure}
The vector space
\[
 R_B=\Span\{A_0,\ldots,A_{q-1}\}
 \subseteq\mathbb C[G_n]
\]
is a unital subalgebra.  There are uniquely determined integers
$c_{ij}^k\ge0$ such that
\begin{equation}\label{eq:class-product}
 A_iA_j=\sum_{k=0}^{q-1}c_{ij}^kA_k.
\end{equation}
\end{lemma}

\begin{proof}
For a local branch $\rho$ put
\[
 U_\rho f(z)=\rho'(z)f(\rho(z))
\]
on the collar.  The chain rule gives
\[
 U_\rho U_\sigma=U_{\sigma\circ\rho}.
\]
The local-inverse operator associated with a class is
$E_i=\sum_{\rho\in\mathcal G_i}U_\rho$.  Therefore
\[
 E_iE_j
 =\sum_{\rho\in\mathcal G_i}\sum_{\sigma\in\mathcal G_j}
       U_{\sigma\circ\rho}.
\]
On the collar, $\sigma\circ\rho$ is the group product in $G_n$.

By Theorem~\ref{thm:DSZ}, $E_iE_j\in\Alg$ and hence
\[
 E_iE_j=\sum_{k=0}^{q-1}a_kE_k
\]
for some scalars $a_k$.  At a generic point $z$ of the collar, the
points $\rho_0(z),\ldots,\rho_{n-1}(z)$ are distinct.  Evaluation at
these points gives linearly independent functionals on $A^2(\D)$:
indeed, finite-point interpolation can be performed by polynomials.
Since every $\rho'(z)$ is nonzero, comparison of the coefficients
of the evaluation functionals shows that the coefficient of
$U_\tau$ in the double sum is constant as $\tau$ ranges over a fixed
class $\mathcal G_k$.  This constant is precisely the number of
representations
\[
 \tau=\sigma\circ\rho,\qquad
 \rho\in\mathcal G_i,\quad \sigma\in\mathcal G_j.
\]
It is therefore a nonnegative integer $c_{ij}^k$, independent of
$\tau\in\mathcal G_k$.  This proves \eqref{eq:class-product}.
The identity class is a singleton, so $A_0$ is the identity of $R_B$.
\end{proof}

\begin{lemma}[Involution and valency identities]
\label{lem:valency}
For every $i$ there is a unique index $i^*$ such that
\[
 \mathcal G_i^{-1}=\mathcal G_{i^*}.
\]
In particular, $d_{i^*}=d_i$ and $A_i^*=A_{i^*}$, where the
involution on the group algebra is induced by
$\rho^*=\rho^{-1}$.  Moreover,
\begin{equation}\label{eq:valency}
 \sum_{k=0}^{q-1}c_{ij}^k d_k=d_id_j,
 \qquad
 \sum_{i=0}^{q-1}c_{ij}^k=d_j.
\end{equation}
\end{lemma}

\begin{proof}
Interchanging the two coordinates of $\SB^\circ$ permutes its
components and replaces each symmetry germ by its inverse germ. This
gives the first assertion; on the common boundary collar inversion is
ordinary inversion in the cyclic group.  The first identity in
\eqref{eq:valency} follows by counting all pairs in
$\mathcal G_i\times\mathcal G_j$ according to the class containing
their product.

For the second identity, fix $\tau\in\mathcal G_k$.  For every
$\sigma\in\mathcal G_j$ there is exactly one
$\rho=\tau\sigma^{-1}\in G_n$ such that $\tau=\sigma\rho$.
As the classes $\mathcal G_i$ partition $G_n$, summing the number
of such pairs over $i$ gives exactly $d_j$.  This is the second
identity.
\end{proof}

\begin{definition}[The local-inverse hypergroup]
\label{def:hypergroup}
Let
\[
 H_B=\{e_0,\ldots,e_{q-1}\}
\]
be a set in bijection with the local-inverse classes.  Define
\[
 \delta_{e_i}*\delta_{e_j}
   =\sum_{k=0}^{q-1}p_{ij}^k\delta_{e_k},
 \qquad
 p_{ij}^k=\frac{c_{ij}^kd_k}{d_id_j},
 \qquad
 e_i^*=e_{i^*}.
\]
\end{definition}

\begin{theorem}[Hypergroup theorem]
\label{thm:hypergroup}
The data in Definition~\ref{def:hypergroup} define a finite
commutative hypergroup.  Its identity is $e_0$, its Haar weights are
\[
 m(e_i)=d_i,
\]
and its normalized Haar probability measure is
\[
 \mu(e_i)=\frac{d_i}{n}.
\]
In particular,
\[
 |H_B|=q=\#\pi_0(\SB^\circ),\qquad
 \sum_{i=0}^{q-1}d_i=n.
\]
\end{theorem}

\begin{proof}
By Lemma~\ref{lem:closure}, the class sums form an associative
algebra.  Dividing $A_i$ by $d_i$ gives
\[
 \frac{A_i}{d_i}\frac{A_j}{d_j}
   =\sum_k\frac{c_{ij}^kd_k}{d_id_j}\frac{A_k}{d_k}.
\]
Thus the proposed convolution is associative.  The coefficients
$p_{ij}^k$ are nonnegative.  The first identity in
\eqref{eq:valency} gives
\[
 \sum_kp_{ij}^k=1.
\]
The identity element is $e_0$, since
$\mathcal G_0=\{\rho_0\}$.

The group $G_n$ is abelian, so the class-sum algebra and the
hypergroup convolution are commutative.  Lemma~\ref{lem:valency}
gives the involution and $d_{i^*}=d_i$.  The coefficient of the
identity class in $A_iA_j$ is nonzero precisely when
$j=i^*$; in that case it is $d_i$.  Hence
$p_{ij}^0>0$ if and only if $j=i^*$, as required for the
hypergroup involution.

It remains to verify Haar invariance.  For fixed $j,k$, the second
identity in \eqref{eq:valency} yields
\[
 \begin{aligned}
 \sum_i m(e_i)p_{ij}^k
 &=\sum_i d_i\frac{c_{ij}^kd_k}{d_id_j}\\
 &=\frac{d_k}{d_j}\sum_i c_{ij}^k
 =d_k=m(e_k).
 \end{aligned}
\]
Finally, $\sum_i d_i=|G_n|=n$, so the normalized Haar probability
measure has the stated form.
\end{proof}

\begin{remark}[Schur-ring viewpoint]
The algebra $R_B$ is a unital subalgebra of $\mathbb C[\mathbb Z_n]$
with a basis consisting of sums over the parts of a partition,
containing the identity singleton and closed under inversion.
Its structure constants in this basis are nonnegative integers.
Thus $R_B$ is a Schur-ring-type algebra over the cyclic group
$\mathbb Z_n$.  The hypergroup $H_B$ is obtained by normalizing this
distinguished basis.  This observation is useful when comparing
different Blaschke products or asking which finite hypergroups can
occur.
\end{remark}

\section{The hypergroup representation and the joint commutant}

We now connect the finite hypergroup to the operator algebra on
$A^2(\D)$.

\begin{theorem}[Faithful hypergroup representation]
\label{thm:representation}
For $e_i\in H_B$, define
\begin{equation}\label{eq:pi}
 \pi(\delta_{e_i})=\frac{1}{d_i}E_i.
\end{equation}
Then $\pi$ extends linearly to a faithful unital $*$-representation
\[
 \pi:\mathbb C[H_B]\longrightarrow\mathcal B(A^2(\D))
\]
whose range is exactly
\[
 \pi(\mathbb C[H_B])=\{M_B,M_B^*\}'.
\]
Consequently,
\[
 \mathbb C[H_B]\cong\{M_B,M_B^*\}'
\]
as finite-dimensional commutative $C^*$-algebras.
\end{theorem}

\begin{proof}
The chain rule and the class-sum multiplication formula give
\[
 E_iE_j=\sum_kc_{ij}^kE_k.
\]
Therefore
\[\pi(\delta_{e_i})\pi(\delta_{e_j})=\frac{E_iE_j}{d_id_j}=\sum_k\frac{c_{ij}^k}{d_id_j}E_k=\sum_k\frac{c_{ij}^kd_k}{d_id_j}\frac{E_k}{d_k}=\pi(\delta_{e_i}*\delta_{e_j}).\]
Thus $\pi$ is multiplicative.  By
Theorem~\ref{thm:DSZ}, $E_i^*=E_{i^*}$ and
$d_{i^*}=d_i$, so
\[
 \pi(\delta_{e_i})^*
 =\frac{E_i^*}{d_i}
 =\frac{E_{i^*}}{d_{i^*}}
 =\pi(\delta_{e_{i^*}}).
\]
Since $d_0=1$ and $E_0=I$, the representation is unital.

The operators $E_0,\ldots,E_{q-1}$ are linearly independent by
Theorem~\ref{thm:DSZ}.  Hence the images of the basis elements
$\delta_{e_i}$ are linearly independent, and $\pi$ is faithful.
Finally,
\[
 \pi(\mathbb C[H_B])
 =\Span\{E_0,\ldots,E_{q-1}\}
 =\{M_B,M_B^*\}'
\]
by \eqref{eq:commutant-span}.  A faithful $*$-representation of a
finite-dimensional $*$-algebra into $\mathcal B(A^2(\D))$ identifies
it with a finite-dimensional $C^*$-algebra.
\end{proof}

\section{Characters and reducing subspaces}

Let $\widehat H_B$ denote the character space of the finite
commutative hypergroup $H_B$.  Equivalently, $\widehat H_B$ is the
Gelfand spectrum of the finite-dimensional commutative $C^*$-algebra
$\mathbb C[H_B]$.  A character is a multiplicative linear functional
$\chi:\mathbb C[H_B]\to\C$ with $\chi(\delta_{e_0})=1$ and
$\chi(a^*)=\overline{\chi(a)}$.

\begin{theorem}[Character projections]
\label{thm:projections}
For every $\chi\in\widehat H_B$, let $p_\chi$ be the minimal
projection in $\mathbb C[H_B]$ corresponding under the Gelfand
transform to the characteristic function of $\{\chi\}$.  Put
\[
 P_\chi=\pi(p_\chi),\qquad
 \mathcal M_\chi=\Ran P_\chi.
\]
Then:
\begin{enumerate}[label=\textup{(\arabic*)}]
\item $P_\chi$ is a nonzero minimal orthogonal projection in
      $\{M_B,M_B^*\}'$;
\item the subspaces $\mathcal M_\chi$ are pairwise orthogonal and
      \[
       A^2(\D)=\bigoplus_{\chi\in\widehat H_B}\mathcal M_\chi;
      \]
\item each $\mathcal M_\chi$ is a minimal reducing subspace for $M_B$;
\item every reducing subspace of $M_B$ is uniquely of the form
      \[
       \mathcal M_\Lambda
       =\bigoplus_{\chi\in\Lambda}\mathcal M_\chi,
       \qquad \Lambda\subseteq\widehat H_B.
      \]
\end{enumerate}
In particular,
\[
 \#\{\text{minimal reducing subspaces of }M_B\}
 =|\widehat H_B|=|H_B|=q.
\]
\end{theorem}

\begin{proof}
Since $\mathbb C[H_B]$ is a finite-dimensional commutative
$C^*$-algebra, its minimal projections are precisely the
characteristic functions of the singleton points of its Gelfand
spectrum.  Thus
\[
 p_\chi=p_\chi^*=p_\chi^2,\qquad
 p_\chi p_\psi=0\quad(\chi\ne\psi),\qquad
 \sum_{\chi\in\widehat H_B}p_\chi=1.
\]
Applying the faithful unital $*$-representation $\pi$ gives the
same relations for the operators $P_\chi$.  Each $P_\chi$ is
nonzero and minimal in the range algebra, and the projections sum
to the identity.  This proves the orthogonal decomposition.

Every $P_\chi$ belongs to $\{M_B,M_B^*\}'$, so its range reduces
$M_B$.  If $\mathcal N$ is a nonzero proper reducing subspace of
$\mathcal M_\chi$, its orthogonal projection (viewed on
$A^2(\D)$) belongs to the joint commutant and is a nonzero proper
subprojection of $P_\chi$.  This contradicts minimality.  Hence
$\mathcal M_\chi$ is minimal reducing.

Conversely, the orthogonal projection onto any reducing subspace
of $M_B$ belongs to $\{M_B,M_B^*\}'$.  Under the Gelfand
isomorphism this projection is a projection in
$C(\widehat H_B)$, hence the characteristic function of a unique
subset $\Lambda\subseteq\widehat H_B$.  It is therefore the sum
of the corresponding minimal projections.  Applying $\pi$
proves the last assertion and uniqueness.
\end{proof}

\begin{proposition}[Explicit character projections]\label{prop:explicit-projections}
For a character $\chi$, set $s_\chi=\sum_i d_i|\chi(e_i)|^2$. Then
\[
 p_\chi=\frac1{s_\chi}\sum_i d_i\overline{\chi(e_i)}\delta_{e_i},
 \qquad P_\chi=\frac1{s_\chi}\sum_i\overline{\chi(e_i)}E_i.
\]
\end{proposition}
\begin{proof}
Use the faithful orbital matrix model of Section~\ref{sec:monodromy}
and its normalized trace $\tau=n^{-1}\operatorname{Tr}$. For
$h_i=Q_i/d_i$, one has
$\tau(h_i^*h_j)=\delta_{ij}/d_i$. Write the minimal projection as
$p_\chi=\sum_i b_i h_i$ and put $t_\chi=\tau(p_\chi)>0$.
Since $h_i^*p_\chi=\overline{\chi(e_i)}p_\chi$, taking traces gives
$b_i/d_i=\overline{\chi(e_i)}t_\chi$. Applying $\chi$ to the
expansion gives $1=t_\chi\sum_i d_i|\chi(e_i)|^2$. The formula
for $p_\chi$ follows, and applying $\pi$ gives the second formula.
\end{proof}

\begin{proposition}[The distinguished reducing subspace]
\label{prop:distinguished}
The map
\[
 (\Gamma_B f)(z)=\frac{B'(z)}{\sqrt n}f(B(z))
\]
is an isometry on $A^2(\D)$, and the projection associated with the
trivial character is
\[
 P_{\mathrm{triv}}=\frac1n\sum_i E_i=\Gamma_B\Gamma_B^*,\qquad
 \operatorname{Ran}P_{\mathrm{triv}}
 =\{B'(f\circ B):f\in A^2(\D)\}.
\]
On this range $M_B$ is unitarily equivalent to $M_z$.
\end{proposition}
\begin{proof}
The $n$-sheeted area formula gives
$\|B'(f\circ B)\|_2^2=n\|f\|_2^2$. Changing variables in the
inner product gives, at a regular value $t$,
\[
 (\Gamma_B^*g)(t)=\frac1{\sqrt n}
          \sum_{B(w)=t}\frac{g(w)}{B'(w)}.
\]
This agrees with the analytic adjoint function; hence its apparent
singularities are removable. Substitution gives
$\Gamma_B\Gamma_B^*=n^{-1}\sum_i E_i$, using
$\rho'(z)=B'(z)/B'(\rho(z))$. Finally,
$M_B\Gamma_B=\Gamma_B M_z$, and the preceding character formula
for $\chi=1$ identifies the projection.
\end{proof}

\section{Examples}\label{sec:examples}

\subsection{The monomial $B(z)=z^n$}

Let $B(z)=z^n$ and $\omega=e^{2\pi i/n}$.  Its local inverses are
\[
 \rho_k(z)=\omega^kz,\qquad 0\le k<n.
\]
They are globally defined and form the cyclic group $\mathbb Z_n$.
Every class is a singleton, so $H_B\cong\mathbb Z_n$ and
\[
 e_j*e_k=e_{j+k\;(\mathrm{mod}\ n)}.
\]
The associated operators are
\[
 (E_kf)(z)=\omega^k f(\omega^kz).
\]
The factor $\omega^k$ is the derivative $\rho_k'(z)$ and is
essential for the Bergman-space adjoint and representation
identities.

For $r=0,\ldots,n-1$, define
\[
 P_r=\frac1n\sum_{k=0}^{n-1}\omega^{-rk}E_k.
\]
If $f(z)=\sum_{m\ge0}a_mz^m$, then
\[
 \begin{aligned}
 P_rf(z)
 &=\sum_{m\ge0}a_mz^m
   \left(\frac1n\sum_{k=0}^{n-1}\omega^{k(m+1-r)}\right)\\
 &=\sum_{\substack{m\ge0\\m+1\equiv r\;(\mathrm{mod}\ n)}}
      a_mz^m.
 \end{aligned}
\]
Thus
\[
 \Ran P_r
 =\overline{\Span}\{z^m:m\ge0,\ m+1\equiv r\pmod n\}.
\]
For $r=0$, the congruence means $m\equiv n-1\pmod n$.
These are the $n$ mutually orthogonal minimal reducing subspaces
of $M_{z^n}$ on $A^2(\D)$.

\subsection{Automorphic conjugates}

Let
\[
 \varphi_a(z)=\frac{z-a}{1-\overline a z},\qquad a\in\D,
\]
and let
\[
 (U_af)(z)=\varphi_a'(z)f(\varphi_a(z)).
\]
The change-of-variables formula shows that $U_a$ is unitary on
$A^2(\D)$.  A direct computation gives
\[
 U_aM_{z^n}U_a^{-1}=M_{\varphi_a^n}.
\]
Consequently, $M_{\varphi_a^n}$ has the same reducing-subspace
lattice as $M_{z^n}$, transported by $U_a$.  Its local-inverse
hypergroup is again $\mathbb Z_n$.

\subsection{A cubic with symmetric monodromy}

Consider, for $0<a<1$,
\[
 B_a(z)=z^2\frac{z-a}{1-az}.
\]
Differentiation gives
\[
 B_a'(z)
 =\frac{z\bigl(-2az^2+(3+a^2)z-2a\bigr)}
        {(1-az)^2}.
\]
Besides the critical point $0$, the two roots of the quadratic are
\[
 c_\pm=
 \frac{3+a^2\pm\sqrt{(3+a^2)^2-16a^2}}{4a}.
\]
Their product is $1$.  Since their sum is
$(3+a^2)/(2a)>2$, one root lies in $\D$ and the other outside
$\overline{\D}$.  Denote the root in $\D$ by $c$.  The two critical
points in $\D$ are therefore $0$ and $c$.  They are simple, and
their critical values are distinct: $B_a(0)=0$, whereas
$B_a(c)\ne0$.

The monodromy action of the degree-three proper map
$B_a:\D\to\D$ is transitive.  The two simple critical values give
two distinct transpositions as local monodromy permutations.
A transitive subgroup of $S_3$ generated by these transpositions
is $S_3$.  Hence the monodromy group is $S_3$ and the off-diagonal
part of the fiber product is connected.  There are exactly two
local-inverse classes:
\[
 \mathcal G_0=\{\rho_0\},\qquad
 \mathcal G_1=\{\rho_1,\rho_2\}.
\]
Thus $d_0=1$ and $d_1=2$.  In the class-sum algebra,
\[
 A_1^2=2A_0+A_1.
\]
For $h_0=A_0$ and $h_1=A_1/2$, the hypergroup relation is
\[
 \delta_{e_1}*\delta_{e_1}
 =\frac12\delta_{e_0}+\frac12\delta_{e_1}.
\]
Its two characters are determined by
\[
 \chi(e_0)=1,\qquad
 \chi(e_1)^2=\frac12+\frac12\chi(e_1),
\]
so that $\chi_+(e_1)=1$ and $\chi_-(e_1)=-\frac12$.
The corresponding minimal projections are
\[
 p_+=\frac13e_0+\frac23e_1,\qquad
 p_-=\frac23e_0-\frac23e_1.
\]
Writing $E_1$ for the bounded local-inverse operator associated
with the off-diagonal class, the two reducing projections are
\[
 P_+=\frac13(I+E_1),\qquad
 P_-=\frac13(2I-E_1).
\]
In particular,
\[
 A^2(\D)=\Ran P_+\oplus\Ran P_-.
\]
More concretely, Proposition~\ref{prop:distinguished} gives
\[
 \Ran P_+=\{B_a'(f\circ B_a):f\in A^2(\D)\},\qquad
 \Ran P_-=(\Ran P_+)^\perp.
\]
The operator $E_1$ is the analytically continued weighted branch
sum
\[
 (E_1f)(z)=\rho_1'(z)f(\rho_1(z))
           +\rho_2'(z)f(\rho_2(z)),
\]
initially defined on a collar where the two branches are separate
and then extended to $A^2(\D)$ as in
Theorem~\ref{thm:DSZ}.

\begin{remark}
The cubic computation illustrates why the derivative factors in
\eqref{eq:Ej} must be retained.  Replacing $E_1$ by an unweighted
sum of values on the fiber does not give the Bergman-space
representation used in Theorem~\ref{thm:representation}.
\end{remark}

\section{Monodromy and a realizability criterion}
\label{sec:monodromy}

The preceding construction has a useful finite-permutation interpretation.
It also gives a necessary-and-sufficient criterion for a weighted finite
commutative hypergroup to occur as the local-inverse hypergroup of a finite
Blaschke product.  The relevant finite object is the monodromy permutation
group of the branched covering $B:\D\to\D$.

\subsection{The orbital scheme of the monodromy action}

Let $V$ be the set of critical values of $B$, choose
$t_0\in\D\setminus V$, and label the regular fiber by
\[
 B^{-1}(t_0)=\{x_1,\ldots,x_n\}.
\]
Analytic continuation of the inverse germs along loops in
$\D\setminus V$ gives a transitive permutation group
$G_B\leq S_n$.  Let $G_{B,1}$ be the stabilizer of $1$ in
this action.  The orbits of $G_{B,1}$ on
$\{1,\ldots,n\}$ will be denoted by
\[
 O_0=\{1\},\ O_1,\ldots,O_{q-1}.
\]
For each orbit $O_i$, choose $j_i\in O_i$ and put
\[
 R_i=G_B\cdot(1,j_i)\subseteq\{1,\ldots,n\}^2.
\]
This is independent of the choice of $j_i$ in $O_i$.  The sets
$R_0,\ldots,R_{q-1}$ are precisely the orbits of the diagonal action of
$G_B$ on ordered pairs.  Let $Q_i$ be the adjacency matrix of $R_i$:
\[
 (Q_i)_{rs}=\begin{cases}1,&(r,s)\in R_i,\\0,&(r,s)\notin R_i.
 \end{cases}
\]
Its row sum is the subdegree $d_i=|O_i|$.

\begin{lemma}[Orbital intersection numbers]
\label{lem:orbital}
There are uniquely determined nonnegative integers $a_{ij}^k$ such that
\[
 Q_iQ_j=\sum_{k=0}^{q-1}a_{ij}^kQ_k.
\]
Moreover, $Q_0=I$, $Q_i^T=Q_{i^*}$ for a uniquely determined
involution $i\mapsto i^*$, and
\[
 \sum_k a_{ij}^kd_k=d_id_j,
 \qquad
 \sum_i a_{ij}^k=d_j,
 \qquad
 a_{ij}^0=\begin{cases}d_i,&j=i^*,\\0,&j\ne i^*.
 \end{cases}
\]
\end{lemma}

\begin{proof}
The diagonal action of $G_B$ partitions the ordered pairs into the
relations $R_k$.  The entry $(r,s)$ of $Q_iQ_j$ counts the number of
indices $t$ such that $(r,t)\in R_i$ and $(t,s)\in R_j$.  This number
is constant on each $G_B$-orbit $R_k$, which proves the expansion and
shows that its coefficients are nonnegative integers.
The diagonal orbit is $R_0$, so $Q_0=I$.  Transposition sends a
$G_B$-orbit on ordered pairs to another such orbit, giving $i^*$.
The first sum identity follows by taking row sums in the matrix product.
For the second, fix $(r,s)\in R_k$.  For each $t$ with $(t,s)\in R_j$
there is exactly one $i$ for which $(r,t)\in R_i$.  The number of such
$t$ is the column valency of $R_j$, which equals the row valency of its
transpose relation and hence is $d_{j^*}$.  Since transposition preserves
the cardinality of a relation, $d_{j^*}=d_j$.  This proves the second
identity.  Finally, $(Q_iQ_j)_{rr}$ counts the points $t$ with
$(r,t)\in R_i$ and $(t,r)\in R_j$.  This is $d_i$ if $j=i^*$ and
zero otherwise.
\end{proof}

\begin{theorem}[Monodromy-orbital realization of the local-inverse hypergroup]
\label{thm:orbital}
For a finite Blaschke product $B$ of degree $n$, the local-inverse classes
are naturally identified with the orbitals $R_0,\ldots,R_{q-1}$ of its
monodromy group.  Under this identification, the local-inverse structure
constants are the orbital intersection numbers $a_{ij}^k$.  In particular,
the normalized orbital basis
\[
 h_i=\frac{1}{d_i}Q_i
\]
defines the same finite hypergroup as Definition~\ref{def:hypergroup}:
\[
 \delta_{e_i}*\delta_{e_j}
 =\sum_k\frac{a_{ij}^kd_k}{d_id_j}\,\delta_{e_k}.
\]
Furthermore, the orbital adjacency algebra
$\Span\{Q_0,\ldots,Q_{q-1}\}$ is commutative.
\end{theorem}

\begin{proof}
The standard monodromy description of the unbranched fiber product
$\SB^\circ$ says that its connected components correspond to the orbits of the diagonal monodromy
action on ordered pairs of sheets.  Indeed, after choosing the first
sheet to be $1$, two pairs $(1,r)$ and $(1,s)$ lie in the same diagonal
orbit exactly when an element of the point stabilizer
$G_{B,1}$ sends $r$ to $s$.  This is precisely the
analytic-continuation equivalence relation defining the local-inverse
classes.

To identify the multiplication constants, choose a regular value $t$
near the boundary and write its inverse images as
$z_1(t),\ldots,z_n(t)$.  For $(r,s)\in R_i$, let $\rho_{rs}$ be the
corresponding local branch satisfying
$\rho_{rs}(z_r(t))=z_s(t)$.  Differentiating
$B(\rho_{rs}(z))=B(z)$ gives
\[
 \rho_{rs}'(z_r(t))=\frac{B'(z_r(t))}{B'(z_s(t))}.
\]
Consequently, on the vector of fiber values
$v_f(t)=(f(z_1(t)),\ldots,f(z_n(t)))^T$, the local-inverse operator
$E_i$ acts by the matrix
\[
 D(t)Q_iD(t)^{-1},\qquad
 D(t)=\operatorname{diag}\bigl(B'(z_1(t)),\ldots,B'(z_n(t))\bigr).
\]
Because the points $z_1(t),\ldots,z_n(t)$ are distinct, polynomial
interpolation realizes every vector in $\mathbb C^n$ as a fiber-value
vector.  Thus the fiber-matrix representation is faithful on the span
of the local-inverse operators.  Since conjugation by $D(t)$ preserves
products, the multiplication constants of the $E_i$ are exactly the
intersection numbers of the $Q_i$.

Finally, boundary monodromy supplies an $n$-cycle $c\in G_B$.
Every orbital matrix commutes with its permutation matrix $P_c$.
Since $P_c$ has simple spectrum, its commutant is commutative.
Thus the orbital algebra is commutative without using an operator
commutativity theorem.
The normalization and hypergroup axioms now follow from
Lemma~\ref{lem:orbital} by the same counting argument as in
Theorem~\ref{thm:hypergroup}.
\end{proof}

\begin{remark}[A useful correction to the purely cyclic viewpoint]
The boundary branches do form a cyclic deck group, and the local-inverse
classes can be represented by subsets of that group.  However, the
intrinsic finite object is more transparently the orbital scheme of the
monodromy action.  The cyclic class-sum description is a boundary model
for this algebra; the monodromy description explains why the structure
constants are intersection numbers and gives a route to a realization
criterion.  In particular, one should not identify an arbitrary
partition of $\mathbb Z_n$ with a realizable local-inverse partition
without checking the branched-cover monodromy constraints below.
\end{remark}

\subsection{Branch-cycle data and the realizability theorem}

For a permutation $\sigma\in S_n$, let
\[
 \operatorname{ind}(\sigma)=n-\#\{\text{cycles of }\sigma\},
\]
where fixed points are counted as cycles.  This is the total ramification
index contributed by a branch permutation.  A \emph{disk branch-cycle
datum of degree $n$} is a tuple
\[
 \boldsymbol\sigma=(\sigma_1,\ldots,\sigma_s)\in S_n^s
\]
with each $\sigma_j\ne 1$, such that
\[
 c:=\sigma_1\cdots\sigma_s
 \quad\text{is an $n$-cycle},\qquad
 \sum_{j=1}^s\operatorname{ind}(\sigma_j)=n-1.
\]
For $n=1$ we allow the empty tuple, with product the identity on one
letter and index sum zero. For $n>1$ one necessarily has
$1\leq s\leq n-1$.

The subgroup $G_{\boldsymbol\sigma}=\langle\sigma_1,\ldots,\sigma_s\rangle$
is transitive because it contains the $n$-cycle $c$.  Let
$G_{\boldsymbol\sigma,1}$ be the stabilizer of $1$.  The orbitals of
$G_{\boldsymbol\sigma}$ on ordered pairs define a weighted orbital
hypergroup, with weights given by the subdegrees of
$G_{\boldsymbol\sigma,1}$.

In the statement below, a \emph{weighted} finite hypergroup means a finite
commutative hypergroup equipped with its Haar weight normalized by
$m(e_0)=1$; isomorphisms are required to preserve this weight.

\begin{theorem}[Branch-cycle realizability criterion]
\label{thm:realization}
Let $K$ be a finite weighted commutative hypergroup.  The following are
equivalent.
\begin{enumerate}[label=\textup{(\arabic*)}]
\item There is a finite Blaschke product $B$ such that
      $K\cong H_B$ as a weighted hypergroup.
\item There are an integer $n\geq 1$ and a disk branch-cycle datum
      $\boldsymbol\sigma=(\sigma_1,\ldots,\sigma_s)\in S_n^s$
      such that $K$ is isomorphic, preserving convolution, involution,
      and Haar weights, to the orbital hypergroup of
      $(G_{\boldsymbol\sigma},G_{\boldsymbol\sigma,1})$.
\end{enumerate}
In this correspondence the Haar weights are the subdegrees
$d_i=|G_{\boldsymbol\sigma,1}\cdot j_i|$, and their sum is $n$.
\end{theorem}

\begin{proof}
Assume first that $K\cong H_B$.  Let $V$ be the set of critical values
of $B$.  Choose standard positively oriented loops around the points
of $V$, based at a regular value near the boundary.  Their monodromy
permutations $\sigma_1,\ldots,\sigma_s$ generate the monodromy group.
The product is the monodromy around the boundary, which is an $n$-cycle
because $B|_{\T}:\T\to\T$ has degree $n$.  The Riemann--Hurwitz
formula for the proper map of disks gives
\[
 \sum_{j=1}^s\operatorname{ind}(\sigma_j)=n-1.
\]
Theorem~\ref{thm:orbital} identifies $H_B$ with the orbital hypergroup
of this branch-cycle datum.  This proves (1)$\Rightarrow$(2).

Conversely, suppose a disk branch-cycle datum is given.  Choose distinct
points $b_1,\ldots,b_s$ in $\D$ and standard loops around them.  The
Riemann existence theorem (see \cite{Miranda}) produces a connected degree-$n$ branched
cover of the disk with the prescribed monodromy.  It is connected
because the monodromy group contains the $n$-cycle $c$.  The boundary
monodromy has one cycle, so the covering surface has one boundary
component.  Its Euler characteristic is
\[
 \chi(X)=n-\sum_{j=1}^s\operatorname{ind}(\sigma_j)=1.
\]
A connected orientable surface with one boundary component and Euler
characteristic one is a topological disk.  Equip it with the complex
structure pulled back from the target away from the branch points and
extend across the branch points using the standard local model
$w\mapsto w^m$.  Its simply connected interior is conformally $\D$: uniformization
leaves only $\D$ or $\C$, and the latter is excluded by Liouville
since the covering map is a nonconstant bounded holomorphic function.  The resulting proper holomorphic map $B:\D\to\D$ has
degree $n$, hence is a finite Blaschke product. Indeed, form the Blaschke product
with its finitely many zeros, counted with multiplicity. The quotient
has no zeros, and properness implies $|B(z)|\to1$ uniformly as
$|z|\to1$. The logarithm of the modulus of the quotient is harmonic
and tends to zero at the boundary. The maximum principle makes it
zero, so the quotient is a unimodular constant.  Its monodromy group
and point stabilizer are the prescribed pair
$(G_{\boldsymbol\sigma},G_{\boldsymbol\sigma,1})$.  Applying
Theorem~\ref{thm:orbital} shows that its local-inverse hypergroup is
isomorphic to $K$.  This proves (2)$\Rightarrow$(1).
\end{proof}

\begin{corollary}[Cyclic orbital structure]
\label{cor:circulant}
Let $\boldsymbol\sigma$ be a disk branch-cycle datum and let
$c=\sigma_1\cdots\sigma_s$.  Identify the $n$ sheets with $\mathbb Z_n$
by labeling them $c^j(1)$, $j\in\mathbb Z_n$.  Every orbital relation
of $G_{\boldsymbol\sigma}$ is a union of cyclic diagonals
\[
 \{(x,x+k):x\in\mathbb Z_n\}.
\]
Consequently its adjacency matrices are circulant, and its orbital
algebra is a Schur-ring-type subalgebra of $\mathbb C[\mathbb Z_n]$.
In particular, every realizable local-inverse hypergroup is a cyclic
Schur-ring hypergroup equipped with a branch-cycle realization as in
Theorem~\ref{thm:realization}.
\end{corollary}

\begin{proof}
Each orbital is invariant under simultaneous application of
$c\in G_{\boldsymbol\sigma}$. In the labeling by $c^j(1)$, this is
$(r,s)\mapsto(r+1,s+1)$, whose orbits are the cyclic diagonals.
Thus each adjacency matrix is circulant. Orbital intersection counting
proves closure under multiplication; transpose gives the involution.
The corresponding cyclic difference sets partition $\mathbb Z_n$ and
contain the identity singleton. This is a Schur ring over
$\mathbb Z_n$. No realizability theorem is needed for this argument.
\end{proof}

\begin{example}[The cyclic and rank-two cases]
For $B(z)=z^n$, the monodromy group is generated by the $n$-cycle
$c=(1\ 2\ \cdots\ n)$.  Its point stabilizer is trivial, so all
$n$ point-stabilizer orbits are singletons; each orbital on ordered
pairs has $n$ elements.  The resulting hypergroup is the group
hypergroup of $\mathbb Z_n$.

For $n\geq2$, at the other extreme, suppose the branch cycles are $n-1$
transpositions whose product is an $n$-cycle.  The graph whose edges
are these transpositions is connected, since their product acts
transitively.  The transpositions therefore generate $S_n$.  The
point stabilizer $S_{n-1}$ has two orbits, of sizes $1$ and $n-1$.
Writing $e_0$ for the identity relation and $e_1$ for the off-diagonal
relation, one has
\[
 Q_1^2=(n-1)Q_0+(n-2)Q_1,
\]
and hence
\[
 \delta_{e_1}*\delta_{e_1}
 =\frac{1}{n-1}\delta_{e_0}
  +\frac{n-2}{n-1}\delta_{e_1}.
\]
Thus every simply branched degree-$n$ disk cover with distinct critical
values has this same two-point local-inverse hypergroup.  The cubic
example in Section~\ref{sec:examples} is the case $n=3$.
\end{example}

\begin{remark}
The theorem is a finite, effective criterion rather than a list of
hypergroups by cardinality.  To test a proposed weighted hypergroup,
first set $n=\sum_{x\in K}m(x)$. Each weight must be a positive
integer and the numbers $p_{ij}^k m(e_i)m(e_j)/m(e_k)$ must be
nonnegative integers. If these necessary conditions hold,
one may enumerate the finitely many permutation tuples of length
at most $n-1$ with product an $n$-cycle and
total index $n-1$, compute the point-stabilizer orbitals, and compare
their intersection numbers and subdegrees with the proposed data.
It also shows that realizability is constrained by genus-zero
branch-cycle data; an arbitrary finite commutative hypergroup need not
be realizable.
\end{remark}

\subsection{A consequence for unitary equivalence}

\begin{corollary}[A unitary-equivalence obstruction]
\label{cor:unitary}
Let $B$ and $C$ be finite Blaschke products.  If
$M_B$ and $M_C$ are unitarily equivalent on $A^2(\D)$, then
\[
 \#\pi_0(\mathcal S_B^\circ)
 =\#\pi_0(\mathcal S_C^\circ).
\]
Equivalently, their local-inverse hypergroups have the same cardinality.
Moreover, a unitary intertwiner carries the family of minimal reducing
subspaces of $M_B$ bijectively onto that of $M_C$, and the corresponding
restrictions of the two operators are unitarily equivalent.
\end{corollary}

\begin{proof}
If $U M_B=M_C U$, then conjugation by $U$ maps
$\{M_B,M_B^*\}'$ onto $\{M_C,M_C^*\}'$.  It therefore preserves the
dimension of these finite-dimensional algebras and maps their minimal
projections bijectively onto one another.  By Theorem~\ref{thm:DSZ} and Theorem~\ref{thm:projections}, these
dimensions are the numbers of local-inverse classes, and the ranges
of the minimal projections are exactly the minimal reducing
subspaces.  Restricting
$U$ to these ranges proves the assertion.
\end{proof}

\begin{remark}
The preceding corollary is a necessary condition, not a classification
of unitary equivalence.  An abstract isomorphism of the finite
hypergroups, or merely equality of their character tables, does not by
itself produce a unitary intertwiner between $M_B$ and $M_C$.  The
hypergroup records the finite commutant structure; unitary equivalence
also involves the concrete action of $M_B$ on each minimal reducing
summand.  A full unitary-equivalence classification therefore requires
additional analytic invariants of these restrictions.
\end{remark}

\section{Further questions}

The branch-cycle criterion reduces realizability to a finite permutation
problem, but it does not yet give a closed list of all possible weighted
hypergroups in every degree.  Several questions remain.

\begin{enumerate}[label=\textup{(\arabic*)}]
\item \emph{Enumeration of realizable cyclic Schur rings.}  Determine
which cyclic Schur-ring partitions admit a branch-cycle datum with
product an $n$-cycle and total index $n-1$.  This asks for a more
explicit classification than the necessary-and-sufficient permutation
criterion of Theorem~\ref{thm:realization}.

\item \emph{Monodromy group reconstruction.}  To what extent can the
monodromy group, or its point stabilizer, be recovered from the weighted
hypergroup?  Distinct transitive permutation groups can have isomorphic
orbital algebras, so additional data may be necessary.

\item \emph{Unitary equivalence.}  If two finite Blaschke products give
isomorphic weighted local-inverse hypergroups, what analytic invariants
of the restrictions to their minimal reducing subspaces determine
whether the multiplication operators are unitarily equivalent?

\item \emph{Beyond the disk.}  It is natural to ask whether analogous
monodromy hypergroups can be constructed for proper holomorphic maps
between multiply connected planar domains or higher-dimensional
bounded domains.  In those settings the commutant need not be
commutative, so one may need noncommutative association schemes or
finite-dimensional fusion algebras instead.
\end{enumerate}

\appendix
\section{Direct analytic proof by normalized fiber values}
\label{app:analytic-proofs}

We give an independent proof of Theorems~\ref{thm:DSZ} and
\ref{thm:DPW}. The only general tools used here are change of variables,
Stone--Weierstrass, the spectral theorem for a normal multiplication
operator, and elementary holomorphic function theory. The fiber model is
related to the Bergman bundle model in \cite{DKX}; all steps needed here
are proved below. In particular, no local-inverse commutant theorem is
assumed.

Put $Y=\D\setminus\Sigma$ and $X=B^{-1}(Y)$. Choose local inverse
branches $z_1(t),\ldots,z_n(t)$ of $B$ over a simply connected regular
value neighborhood. Define normalized fiber values by
\begin{equation}\label{eq:fiber-transform}
 (\mathcal F f)_r(t)=z_r'(t)f(z_r(t))
             =\frac{f(z_r(t))}{B'(z_r(t))}.
\end{equation}
A different branch labeling permutes these coordinates. Thus these
vectors are sections of a flat Hermitian bundle with permutation
transition matrices. For measurable statements one may cut the target
disk along finitely many arcs of area zero and label the sheets there.
Its inverse image also has area zero, by local biholomorphy off a finite
set. No individual symmetry branch on an arbitrary cut source disk is
assumed to be an almost-everywhere bijection.

\subsection{The fiber isometry and its constant matrix operators}

\begin{lemma}\label{lem:fiber-isometry}
The map $\mathcal F$ extends to a unitary from $L^2(\D,dA)$ onto the
space of square-integrable measurable sections of the permutation
bundle, with norm
\[
 \|f\|_2^2=\int_Y\sum_{r=1}^n
       \frac{|f(z_r(t))|^2}{|B'(z_r(t))|^2}\,dA(t).
\]
Under this map multiplication by $B$ becomes multiplication by $t$.
There is no factor $n^{-1/2}$ in \eqref{eq:fiber-transform} for this norm.
\end{lemma}
\begin{proof}
Partition $Y$, up to a null set, into disjoint measurable subsets of
evenly covered coordinate disks. On each sheet apply ordinary change
of variables $t=B(z)$ and sum over sheets and subsets. This proves the
norm identity. Given any measurable section $v$, set
$f(z_r(t))=B'(z_r(t))v_r(t)$. Permutation compatibility makes this
well-defined almost everywhere, and the same identity proves
surjectivity. The intertwining identity follows from $B(z_r(t))=t$.
\end{proof}

Let $G_B$ act on $\C^n$ by permutation matrices $P_g$. Write
\[
 \mathfrak C_B=\{A\in M_n(\C):AP_g=P_gA\text{ for all }g\in G_B\}.
\]
For $A\in\mathfrak C_B$, constant matrix multiplication in continued
fiber coordinates is well-defined, since it is compatible with all
monodromy permutations. Denote its conjugate under $\mathcal F$ by
$\widetilde T_A$ on $L^2(\D)$.

\begin{lemma}\label{lem:constant-matrix}
The space $A^2(\D)$ reduces $\widetilde T_A$, and its restriction $T_A$
belongs to $\Alg$. The map
\[
 A\longmapsto T_A
\]
is a faithful unital $*$-homomorphism, and $\|T_A\|\leq\|A\|$.
\end{lemma}
\begin{proof}
For $f\in A^2(\D)$ its image on $X$ is locally
\begin{equation}\label{eq:matrix-operator}
 (T_Af)(z_r(t))=
 B'(z_r(t))\sum_{s=1}^n A_{rs}\frac{f(z_s(t))}{B'(z_s(t))}.
\end{equation}
This is holomorphic and single-valued on $X$. The fiber norm identity
bounds its $L^2$ norm by $\|A\|\|f\|_2$. Each missing point of
$\D\setminus X$ is an isolated removable singularity: the Laurent
series of a holomorphic $L^2$ function on a punctured disk has no
negative powers, as integration over concentric circles shows.
Consequently $\widetilde T_A$ preserves $A^2(\D)$. The same proof
applies to $A^*$, so $A^2(\D)$ reduces $\widetilde T_A$, and
$T_A^*=T_{A^*}$. Multiplication and the identity are preserved already
on $L^2$. Formula~\eqref{eq:matrix-operator} gives commutation with
$M_B$, and its adjoint version gives membership in $\Alg$.

If $T_A=0$, evaluate \eqref{eq:matrix-operator} at any regular fiber.
Interpolation by polynomials of degree at most $n-1$ gives arbitrary
fiber values. Since every $B'(z_r(t))$ is nonzero, $A=0$.
\end{proof}

\subsection{Minimality of the normal extension}

\begin{lemma}\label{lem:minimal-extension}
Multiplication $N=M_B$ on $L^2(\D)$ is the minimal normal extension
of $M_B$ on $A^2(\D)$; explicitly,
\[
 \overline{\Span}\{\overline B^{\,k}f:k\geq0,\ f\in A^2(\D)\}
       =L^2(\D).
\]
\end{lemma}
\begin{proof}
Suppose $h\in L^2(\D)$ is orthogonal to the displayed span. For
$j=0,\ldots,n-1$ and $k,\ell\geq0$, use $f=B^\ell z^j$ to obtain
\[
 0=\int_\D h(z)B(z)^k\overline{B(z)}^{\,\ell}
                   \overline z^{\,j}\,dA(z)
   =\int_Y t^k\overline t^{\,\ell}H_j(t)\,dA(t),
\]
where
\[
 H_j(t)=\sum_{r=1}^n
  \frac{h(z_r(t))\overline{z_r(t)}^{\,j}}{|B'(z_r(t))|^2}.
\]
These are $L^1$ functions: the integral of the sum of the absolute
values is at most $\int_\D|h|\,dA<\infty$. Regard $H_jdA$ as a
finite complex measure on $\overline\D$, zero on the boundary.
Polynomials in $t,\overline t$ are uniformly dense in
$C(\overline\D)$ by Stone--Weierstrass. All their moments vanish,
so $H_j=0$ almost everywhere. At almost every regular fiber, the
$n$ equations $H_j(t)=0$ form a Vandermonde system in the distinct
numbers $\overline{z_r(t)}$. Hence
$h(z_r(t))/|B'(z_r(t))|^2=0$ for every $r$. Change of variables now
gives $h=0$ almost everywhere. This proves density and minimality.
\end{proof}

\begin{lemma}\label{lem:unitary-lift}
Every unitary $W$ on $A^2(\D)$ commuting with $M_B$ has a unitary
extension $\widetilde W$ to $L^2(\D)$ commuting with $N$ and $N^*$.
\end{lemma}
\begin{proof}
On the dense span in Lemma~\ref{lem:minimal-extension} set
\[
 \widetilde W\Big(\sum_k\overline B^{\,k}f_k\Big)
           =\sum_k\overline B^{\,k}Wf_k.
\]
For $f,g\in A^2(\D)$, with inner product linear in the first variable,
\[
 \langle\overline B^{\,k}Wf,\overline B^{\,\ell}Wg\rangle
 =\langle B^\ell Wf,B^kWg\rangle
 =\langle B^\ell f,B^kg\rangle
 =\langle\overline B^{\,k}f,\overline B^{\,\ell}g\rangle.
\]
Thus the definition is well-defined and isometric. Apply the same
construction to $W^{-1}$ to obtain its inverse. Commutation with $N^*$
is immediate on the dense span, and commutation with $N$ follows from
$WBf=BWf$. Boundedness extends both identities to $L^2$.
\end{proof}

\subsection{Holomorphic unitary matrices are constant}

\begin{lemma}\label{lem:unitary-constant}
Every unitary element $W$ of $\Alg$ equals $T_A$ for a constant unitary
matrix $A\in\mathfrak C_B$.
\end{lemma}
\begin{proof}
By Lemma~\ref{lem:unitary-lift}, $\widetilde W$ commutes with the
spectral projections of $N$, namely multiplication by
$\mathbf1_{B^{-1}(\Delta)}$ for Borel sets $\Delta$. In the fiber
model these are scalar multiplications by $\mathbf1_\Delta$.
Consequently $\mathcal F\widetilde W\mathcal F^{-1}$ is given locally
by a measurable matrix $A(t)$ and $A(t)$ is unitary almost everywhere.
For clarity, the elementary decomposability assertion can be seen on
any regular value disk $U$: commuting with scalar multipliers makes
the image of $\mathbf1_U e_j$ the $j$th column $a_j(t)$, and the image
of $\varphi e_j$ equals $\varphi a_j$ for bounded measurable
$\varphi$ supported in $U$. Density gives matrix multiplication on
$L^2(U;\C^n)$. Testing norms of constant vectors on every measurable
subset of $U$ gives $A(t)^*A(t)=I$ almost everywhere.

Take $f_j(z)=z^j$, $0\leq j<n$, and form the matrices
\[
 V(t)=\left(\frac{z_r(t)^j}{B'(z_r(t))}\right)_{r,j},\qquad
 V_W(t)=\left(\frac{(Wf_j)(z_r(t))}{B'(z_r(t))}\right)_{r,j}.
\]
Both matrices are holomorphic on $U$, and
\[
 \det V(t)=\frac{\prod_{r<s}(z_s(t)-z_r(t))}
                       {\prod_r B'(z_r(t))}\ne0.
\]
The fiber identity on the finitely many $f_j$ implies
$A(t)=V_W(t)V(t)^{-1}$ almost everywhere. Its right side supplies a
holomorphic representative. Since it is unitary almost everywhere,
continuity makes it unitary everywhere. For each column $j$,
\[
 \sum_r|A_{rj}(t)|^2=1,\qquad
 0=\partial_t\partial_{\overline t}\sum_r|A_{rj}(t)|^2
   =\sum_r|A_{rj}'(t)|^2.
\]
Thus $A$ is constant on $U$.

Continue the ordered branches along paths in $Y$. The same formula
$V_WV^{-1}$ shows that the matrix is constant in continued coordinates
on each overlapping chart. A loop with monodromy $g$ changes its
value to $P_gAP_g^{-1}$. Constancy along the loop therefore implies
$A=P_gAP_g^{-1}$. Thus $A\in\mathfrak C_B$, and
\eqref{eq:matrix-operator} gives $W=T_A$ on $X$, hence on $\D$.
\end{proof}

\begin{theorem}\label{thm:fiber-centralizer}
The map $A\mapsto T_A$ is a unital $*$-isomorphism
\[
 \mathfrak C_B\simeq\Alg.
\]
\end{theorem}
\begin{proof}
Only surjectivity remains. A unital $C^*$-algebra is linearly spanned
by its unitaries: for a self-adjoint contraction $H$, the element
$U=H+i(I-H^2)^{1/2}$ is unitary and $H=(U+U^*)/2$. Write any
operator as a sum of its self-adjoint real and imaginary parts and
rescale to apply this formula. Lemma~\ref{lem:unitary-constant} puts
all the unitaries of $\Alg$ in the range of $A\mapsto T_A$.
\end{proof}

\subsection{Orbitals, dimension, and commutativity}

\begin{proof}[Proof of Theorem~\ref{thm:DSZ}]
A matrix commutes with every permutation $P_g$ precisely when its
entries are constant on the diagonal $G_B$-orbits of ordered pairs.
Hence the orbital adjacency matrices $Q_0,\ldots,Q_{q-1}$ form a
basis of $\mathfrak C_B$. These orbitals correspond to connected
components of the unbranched fiber product $\SB^\circ$: path lifting
identifies the monodromy of this covering with the diagonal action.
Equivalently, holding the first sheet fixed gives the point-stabilizer
orbits and exactly the local-inverse continuation classes.

For $(r,s)$ in orbital $i$, the symmetry branch
$\rho=z_s\circ B$ near $z_r(t)$ has
$\rho'(z_r(t))=B'(z_r(t))/B'(z_s(t))$. Thus
\eqref{eq:matrix-operator} for $A=Q_i$ is exactly the class sum $E_i$.
Theorem~\ref{thm:fiber-centralizer} proves boundedness, independence,
and spanning. Transposition of pairs gives
$Q_i^*=Q_{i^*}$ and hence $E_i^*=E_{i^*}$. The identity orbital
gives $E_0=I$. Both row and column sums of $Q_i$ are $d_i$:
transitivity makes each constant and counting pairs shows equality.
The matrix Schur bound gives $\|Q_i\|\leq d_i$, so
$\|E_i\|\leq d_i$ as well.
\end{proof}

\begin{proof}[Proof of Theorem~\ref{thm:DPW}]
A loop near the boundary of the target has monodromy an $n$-cycle $c$.
Indeed $B$ has no boundary critical points and its restriction to the
circle is a connected covering of degree $n$. The permutation matrix
$P_c$ has the distinct eigenvalues $1,\omega,\ldots,\omega^{n-1}$.
Its matrix commutant is therefore the commutative algebra of diagonal
matrices in a Fourier eigenbasis. Since
\[
 \mathfrak C_B\subseteq\{P_c\}',
\]
$\mathfrak C_B$ is commutative. Theorem~\ref{thm:fiber-centralizer}
transfers this conclusion to $\Alg$. Alternatively, the boundary
coordinate in Lemma~\ref{lem:root} proves pairwise commutation of the
class sums by the chain rule and the identity theorem.
\end{proof}

\subsection{What the Bergman Gram matrix does and does not prove}

For a regular fiber $w_1,\ldots,w_n$, let
$K_w(z)=(1-\overline wz)^{-2}$. Distinct point evaluations are
independent, by polynomial interpolation, so the Gram matrix
\[
 G(t)=\bigl(K_{w_j}(w_i)\bigr)_{i,j=1}^n
\]
is positive definite. Moreover,
\[
 \ker(M_B^*-\overline t I)=\Span\{K_{w_1},\ldots,K_{w_n}\}.
\]
To check equality, the range of $M_{B-t}$ consists precisely of
functions vanishing at all $w_j$: division removes these simple zeros,
and $1/(B-t)$ is bounded near the unit circle. The range is therefore
the closed subspace of codimension $n$ cut out by these evaluations.
For the matrix of an operator on this kernel fiber, with column
coordinates in the kernel basis, taking the Hilbert-space adjoint
changes $A$ to $G(t)^{-1}A^*G(t)$.

This finite-fiber identity does not itself characterize which matrices
come from the global joint commutant. The missing restriction is the
constant monodromy-compatible matrix condition, proved above using
minimality of the normal extension and holomorphic unitary rigidity.
Together these arguments prove dimension $q$ and commutativity without
assuming either analytic commutant theorem.

\vspace{20pt}

\noindent {\bf AI declaration.} AI were used to assist with part of constructions and  proofs, the exploration and checking of arguments, and the preparation and revision of the exposition. We reviewed and rewrote the resulting material and take full responsibility for the mathematical claims, references, and final manuscript.


\begin{thebibliography}{99}
	
\bibitem{cc2000} 
Cassier, G.; Chalendar, I., 
\emph{The group of the invariants of a finite Blaschke product}, Complex Variables Theory Appl., Vol. 42, No. 3 (2000), 193-206.

\bibitem{Conway}
J.~B. Conway,
\emph{The Theory of Subnormal Operators},
Mathematical Surveys and Monographs, vol.36, American Mathematical Society, Providence, RI, 1991.

\bibitem{DKX}
R.~G. Douglas, D.~K. Keshari, and A. Xu,
\emph{Generalized bundle shift with application to multiplication
operator on the Bergman space},
J. Operator Theory, no.1 75 (2016), 3-19.

\bibitem{DPW}
R.~G. Douglas, M. Putinar, and K. Wang,
\emph{Reducing subspaces for analytic multipliers of the Bergman space},
J. Funct. Anal. 263, no.6 (2012), 1744-1765.

\bibitem{DSZ}
R.~G. Douglas, S. Sun, and D. Zheng,
\emph{Multiplication operators on the Bergman space via analytic continuation},
Adv. Math. 226, no.1 (2011), 541-583.

\bibitem{GSSZ}
K. Guo, S. Sun, D. Zheng, and C. Zhong,
\emph{Multiplication operators on the Bergman space via the Hardy space of the bidisk},
J. Reine Angew. Math. 628 (2009), 129-168.

\bibitem{Stephenson}
K. Stephenson,
\emph{Analytic functions and hypergroups of function pairs},
Indiana Univ. Math. J. , Vol.31, no.6 (1982), 843-884.

\bibitem {gszz2009} 
Guo, Kunyu; Sun, Shunhua; Zheng, Dechao; Zhong, Changyong,
\emph{Multiplication operators on the Bergman space via the Hardy space of the bidisk},
J. Reine Angew. Math., Vol. 628 (2009), 129-168.

\bibitem{Miranda}
R. Miranda,
\emph{Algebraic Curves and Riemann Surfaces},
\newblock Graduate Studies in Mathematics, vol. 5, American Mathematical Society, Providence, RI, 1995.

\bibitem {sun2004}  
Hu, Junyun; Sun, Shunhua; Xu, Xianmin; Yu, Dahai, 
\emph{Reducing subspace of analytic Toeplitz operators on the Bergman space},
Integral Equations and Operator Theory, Vol. 49, No. 3 (2004), 387-395.

\bibitem {t1976} 
J. Thomson, 
\emph{The commutant of a class of analytic Toeplitz operators II},
Indiana Univ. Math. J. , Vol. 25, No. 8 \textbf{33} (1976),
793-800.

\bibitem {t1977} 
J. Thomson, 
\emph{The commutant of a class of analytic Toeplitz operators},
Amer. J. Math., Vol. 99 (1977), 522-529.

\bibitem {t2015} 
Tikaradze Akaki, 
\emph{Multiplication operators on the Bergman spaces of pseudoconvex domains},
New York J. Math., Vol. 21  (2015), 1327-1345.

\bibitem {Xu} 
Xu Anjian,
\emph{Reducing subspaces of analytic Toeplitz operators on the Bergman space of the annulus}, 
Complex Anal. Oper. Theory 13 (2019), no. 8, 4195–4206.

\bibitem{Zhu}
K. Zhu,
\newblock Reducing subspaces for a class of multiplication operators,
\newblock \emph{J. London Math. Soc. (2)} \textbf{62} (2000), no.~2, 553-568.

\end{thebibliography}
\end{document}